\documentclass[11pt]{amsart}

\usepackage[
  margin=1in
]{geometry}

\usepackage{amscd}
\usepackage{amssymb}
\usepackage{amsmath}
\usepackage{amsfonts}
\usepackage{enumerate}
\usepackage[all,cmtip]{xy}
\usepackage{tikz-cd}
\usepackage{hyperref}
\usepackage{xcolor}
\usepackage{adjustbox}
\usepackage{graphicx}
\usepackage[T1]{fontenc}
\usepackage{lmodern}

\newtheorem{thm}{Theorem}[section]
\newtheorem{prop}[thm]{Proposition}
\newtheorem{lem}[thm]{Lemma}
\newtheorem{cor}[thm]{Corollary}

\theoremstyle{definition}
\newtheorem{Def}[thm]{Definition}

\newtheorem{rem}[thm]{Remark}
\newtheorem{const}[thm]{Construction}

\newcommand{\Ss}{\mathbb{S}}
\newcommand{\Zz}{\mathbb{Z}}
\newcommand{\Ee}{\mathbb{E}}
\newcommand{\Ff}{\mathbb{F}_p}
\newcommand{\THH}{\mathrm{THH}}

\makeatletter
\@namedef{subjclassname@2020}{2020 Mathematics Subject Classification}
\makeatother


\numberwithin{equation}{section}

\title{Stability of the Loday Construction for $H\Ff$}

\author[J. Zha]{Jiaxi Zha}
\address{Department of Mathematics, Nankai University, No.94 Weijin Road, Tianjin 300071, P. R. China}
\email{1093913699@qq.com}

\begin{document}

\begin{abstract}
	Let $X$ and $Y$ be pointed spaces such that $\Sigma X\simeq \Sigma Y$. Since the Loday constructions $X\otimes-$ and $Y\otimes-$ on the category of $\Ee_{\infty}$-ring spectra need not be naturally equivalent, some invariants of $\Ee_{\infty}$-ring spectra, such as iterated topological Hochschild homology, are difficult to compute. In this paper, we show that the underlying $\Ee_2$-ring spectra of $X\otimes H\Ff$ and $Y\otimes H\Ff$ are equivalent, although they need not be equivalent as $\Ee_3$-ring spectra. However, we prove that they are equivalent as $\Ee_{\infty}$-ring spectra whenever $X$ and $Y$ are connected. Indeed, we show that the $\Ee_{\infty}$-ring spectrum $X\otimes H\Ff$ is determined by $\mathrm{dim}_{\Ff}H_n(X;\Ff)$ for $n\geq1$, when $X$ is connected. 
\end{abstract}

\maketitle

\section{Introduction}
Let $\mathcal{C}$ be a presentable $\infty$-category. It follows from \cite[Corollary 4.4.4.9]{HTT} that $\mathcal{C}$ is tensored over spaces. That is, there is a functor $\otimes\colon\mathcal{S}\times\mathcal{C}\to\mathcal{C}$, where $\mathcal{S}$ is the  $\infty$-category of spaces. When $\mathcal{C}$ is stable, there is a natural equivalence between functors $X\otimes-$ and $Y\otimes-$ for pointed spaces $X$ and $Y$ with $\Sigma X\simeq \Sigma Y$. A standard example is the $\infty$-category of spectra. In this case, the fact that $X\otimes-$ only depends on the homotopy type of $\Sigma X$ plays an important role in stable homotopy theory and can sometimes simplify computations considerably.

In this paper, we focus on the $\infty$-category $\mathrm{CAlg}(\mathrm{Sp})$ of $\Ee_{\infty}$-ring spectra. Tensoring with spaces (also known as the Loday construction; see \cite{LR22}) in this $\infty$-category gives rise to some interesting invariants. For example, $T^n\otimes-$ is equivalent to the $n$-fold iterated topological Hochschild homology, while $S^n\otimes-$ is equivalent to higher topological Hochschild homology, which is closely related to topological Andr\'e--Quillen homology; see \cite{Bar26,Vee18}. However, for pointed spaces $X$ and $Y$ with $\Sigma X\simeq\Sigma Y$, the functors $X\otimes-$ and $Y\otimes-$ need not be equivalent on $\mathrm{CAlg}(\mathrm{Sp})$. For example, Dundas--Tenti \cite{DT18} showed that $T^2\otimes\mathbb{Q}[t]/t^2$ is not equivalent to $(S^1\vee S^1\vee S^2)\otimes\mathbb{Q}[t]/t^2$.  On the other hand, Lindenstrauss--Richter \cite[Theorem 5.4]{LR22} showed that there is an equivalence of $\Ee_{\infty}$-ring spectra $X\otimes KU\simeq Y\otimes KU$ for connected pointed spaces $X$ and $Y$ with $\Sigma X\simeq\Sigma Y$. This motivates the following weaker notion.

\begin{Def}[{\cite[Definitions 2.1 and 2.3]{LR22}}]\label{def:stable}
	Let $R$ be an $\Ee_{\infty}$-ring spectrum. For $1\leq n\leq\infty$, $R$ is called $\Ee_n$-stable if, for every pair of pointed spaces $X$ and $Y$ with $\Sigma X\simeq\Sigma Y$, the underlying $\Ee_n$-ring spectra of $X\otimes R$ and $Y\otimes R$ are equivalent. It is called stable, if $X\otimes R$ is equivalent to $Y\otimes R$ as spectra.
\end{Def}

Lindenstrauss--Richter provided several examples of $\Ee_{\infty}$-stable spectra in \cite{LR22}. Further examples include Thom spectra associated with maps of grouplike $\Ee_{\infty}$-spaces and commutative Hopf algebra spectra; see \cite{HKL+22,Sch11}. By definition, if $R$ is $\Ee_{\infty}$-stable, then we can compute $X\otimes R$ by choosing a pointed space $Y$ such that $\Sigma X\simeq\Sigma Y$. For example, we can compute iterated topological Hochschild homology via higher topological Hochschild homology
\[T^n\otimes R\simeq (\bigvee_{\varnothing\neq U\subseteq I_n}S^{|U|})\otimes R\simeq\bigotimes_{\varnothing\neq U\subseteq I_n}^R(S^{|U|}\otimes R),\]
where $T^n=(S^1)^n$ is the $n$-torus, $I_n=\{1,\cdots,n\}$, and the tensor product is taken in the $\infty$-category of $\Ee_{\infty}$-$R$-algebras. The homotopy ring of $S^n\otimes H\Ff$ has been computed in \cite{DLR18} for each $n\geq1$. Therefore, if $H\Ff$ is $\Ee_{\infty}$-stable, then this calculation and the equivalence above allow us to determine the graded ring $\pi_*(T^n\otimes H\Ff)$. Indeed, for every odd prime $p$ and $n\geq1$, \cite{Zha26} gives an isomorphism of graded $\Ff$-algebras
\begin{equation}\label{eq:zha26}
	\pi_*(T^n\otimes H\Ff)\cong\bigotimes_{\varnothing\neq U\subseteq I_n}\pi_*(S^{|U|}\otimes H\Ff),
\end{equation}
where the tensor product is taken over $\Ff$. This agreement on homotopy groups raises the question of whether $H\Ff$ is $\Ee_{\infty}$-stable. Our first main theorem shows that $H\Ff$ is not even $\Ee_3$-stable.

\begin{thm}\label{thm1}
	Let $\{*\}\coprod (S^1\vee S^1)$ be based at its isolated point, and let $S^1\coprod S^1$ be based at a point on its first circle. Then
	\[\Sigma(\{*\}\coprod (S^1\vee S^1))\simeq\Sigma(S^1\coprod S^1)\simeq S^1\vee S^2\vee S^2.\]
	However, the underlying $\Ee_3$-ring spectra of $(\{*\}\coprod (S^1\vee S^1))\otimes H\Ff$ and $(S^1\coprod S^1)\otimes H\Ff$ are not equivalent. 
\end{thm}

Nevertheless, as in the case of $KU$ discussed above, $\Ee_{\infty}$-stability holds for $H\Ff$ when we restrict to connected spaces. Indeed, we prove a stronger result. Let $b_n(X)=\mathrm{dim}_{\Ff}H_n(X;\Ff)$ be the $n$-th Betti number of $X$. Our second main theorem shows that, for a connected pointed space $X$, the $\Ee_{\infty}$-ring spectrum $X\otimes H\Ff$ is determined by $b_n(X)$ for $n\geq1$.

\begin{thm}\label{thm2}
	Let $X$ be a connected pointed space. There is a noncanonical equivalence of augmented $\Ee_{\infty}$-$H\Ff$-algebras
	\[X\otimes H\Ff\simeq(\bigvee_{n\geq1}\bigvee_{b_n(X)} S^n)\otimes H\Ff.\]
\end{thm}

Indeed, as we will see in Subsection \ref{subsec4.2}, Theorem \ref{thm2} can be extended to connective $\Ee_{\infty}$-$H\Ff$-algebras with zero cotangent complex over $H\Ff$. 

Note that the underlying spectra of $(\{*\}\coprod (S^1\vee S^1))\otimes H\Ff$ and $(S^1\coprod S^1)\otimes H\Ff$ are both equivalent to $\bigoplus_{i,j\geq0}(\Sigma^{2i+2j}H\Ff\otimes H\Ff)$. We may therefore further ask whether $H\Ff$ is stable. This question was asked by Lindenstrauss--Richter in \cite{LR22}. Our third main theorem, as an application of Theorem \ref{thm2}, gives a positive answer to this question in a stronger form.

\begin{thm}\label{thm3}
	Let $R$ be a connective $\Ee_{\infty}$-$H\Ff$-algebra with $L_{R/H\Ff}\simeq0$. Then $R$ is $\Ee_2$-stable. Moreover, the equivalence in Definition \ref{def:stable} can be taken in the $\infty$-category of $R$-modules.
\end{thm}

\subsection*{Organization}
In Section \ref{sec2}, we recall basic facts about the tensor product of a space with an $\Ee_{\infty}$-ring spectrum and give some technical lemmas that will be used later. Then, in Section \ref{sec3}, we prove that there is an equivalence of augmented $\Ee_{\infty}$-$\Ff$-algebras $T^2\otimes\Ff\simeq(S^1\vee S^1\vee S^2)\otimes\Ff$, which will be used in the proof of Theorem \ref{thm2}. In Section \ref{sec4}, we give the proof of Theorem \ref{thm2} and two applications of it, one of which is Theorem \ref{thm3}. Finally, in Section \ref{sec6}, we prove Theorem \ref{thm1}.

\subsection*{Conventions}
We work with $\infty$-categories throughout, following \cite{HTT,HA}. Therefore, all categories are understood to be $\infty$-categories unless otherwise specified. Moreover,
\begin{enumerate}
\item For two objects $X,Y$ in a category $\mathcal{C}$, we write $[X,Y]_{\mathcal{C}}$ for $\pi_0(\mathrm{Map}_{\mathcal{C}}(X,Y))$. When $\mathcal{C}$ is clear from the context, we simply write $[X,Y]$.
\item The restriction along a functor is denoted by $(-)^*$. The left and right Kan extensions along a functor are denoted by $-_!$ and $-_*$, respectively. The sphere spectrum is denoted by $\Ss$, and $\Sigma^n\Ss$ is denoted by $\Ss^n$.
\item We write $(\mathcal{S},\times)$, $(\mathcal{S}_*,\wedge)$ and $(\mathrm{Sp},\otimes)$ for the category of spaces with the Cartesian product, pointed spaces with the smash product, spectra with the smash product, respectively. 
\item For a commutative ring $R$, the Eilenberg-MacLane spectrum $HR$ is also denoted by $R$. $\Ee_n$-ring spectra are called $\Ee_n$-rings. Maps of $\Ee_n$-rings are called $\Ee_n$-maps.
\item Let $R$ be an $\Ee_{\infty}$-ring. The category of $\Ee_{\infty}$-$R$-algebras is denoted by $\mathrm{CAlg}_R$ and the category of augmented $\Ee_{\infty}$-$R$-algebras is denoted by $\mathrm{CAlg}^{\mathrm{aug}}_R$. When $R=\Ss$, we write $\mathrm{CAlg}(\mathrm{Sp})$ for $\mathrm{CAlg}_{\Ss}$.
\item For a grouplike $\Ee_{\infty}$-space $G$ and an $\Ee_{\infty}$-ring $R$, we write $R[G]$ for $R\otimes\Sigma^{\infty}_+G$. By \cite[Theorem 5.2]{ABG+14}, $R[G]$ is an $\Ee_{\infty}$-ring.
\end{enumerate}

\subsection*{Acknowledgements}
The author is grateful to his advisor Xiangjun Wang for his guidance and support.

\subsection*{AI Statement}
This work originated from the author's attempt to lift the isomorphism on homotopy groups established in \cite{Zha26} to an equivalence of $\Ee_{\infty}$-rings. The author reduced this problem to finding a section of the $\Ee_{\infty}$-map $T^2\otimes\Ff\to S^2\otimes\Ff$ induced by the collapsing map. AI assistance helped the author construct such a section. Subsequently, the author observed that the construction could be generalized and applied to prove a more general result, which leads to Theorem \ref{thm2} of this paper. The author also used AI to assist with language editing, identify typographical errors, find potential gaps in the proofs, search relevant references and simplify some arguments. The author wrote the manuscript, reviewed the AI-generated suggestions, and takes full responsibility for the mathematical content and all statements in the paper.

\section{Preliminaries}\label{sec2}
We begin by recalling the tensor product of a space with an $\Ee_\infty$-ring, which is also known as the Loday construction; see \cite{LR22} for more details. Since $\mathrm{CAlg}_R$ is presentable by \cite[Corollary 3.2.3.5]{HA}, it follows from \cite[Corollary 4.4.4.9]{HTT} that there is a functor $\otimes_R\colon\mathcal{S}\times\mathrm{CAlg}_R\to\mathrm{CAlg}_R$ which sends a pair $(X,A)$ to the colimit
\[X\otimes_RA=\mathrm{colim}(X\xrightarrow{\ A_X \ }\mathrm{CAlg}_R),\]
where $A_X$ is the constant functor with value $A$. We call $X\otimes_RA$ the tensor of $A$ with $X$. When $R=\Ss$, we simply write $\otimes$ for $\otimes_R$. By \cite[Example 2.5]{HY17}, for a fixed $\Ee_{\infty}$-$R$-algebra $A$, the functor $-\otimes_RA$ preserves colimits. In particular, we have equivalences
\begin{equation}\label{eq:-oR1}
	(X\coprod_ZY)\otimes_RA\simeq (X\otimes_RA)\otimes_{Z\otimes_RA}(Y\otimes_RA)
\end{equation}
and
\begin{equation}\label{eq:-oR2}
	(X\times Y)\otimes_RA\simeq X\otimes_R(Y\otimes_RA),
\end{equation}	
since $X\times Y$ is the colimit of the constant functor $X\to\mathcal{S}$ with value $Y$. Moreover, for a span of $\Ee_{\infty}$-$R$-algebras $A\leftarrow B\rightarrow C$, there is an equivalence of functors 
\[(A\otimes_BC)_X\simeq A_X\otimes_{B_X}C_X.\]
Hence we obtain that
\begin{equation}\label{eq:Xo-}
	X\otimes_R(A\otimes_BC)\simeq(X\otimes_RA)\otimes_{(X\otimes_RB)}(X\otimes_RC),
\end{equation}
since pushouts in $\mathrm{CAlg}_R$ are given by relative tensor products.

We also need the reduced tensor in $\mathrm{CAlg}^{\mathrm{aug}}_R$; see \cite[Notation 2.39]{RSV22}. For $X\in\mathcal{S}_*$ and $A\in\mathrm{CAlg}^{\mathrm{aug}}_R$, the reduced tensor product of $A$ with $X$ is defined by
\[X\odot_RA:=\mathrm{cofib}(\{*\}\otimes_RA\longrightarrow X\otimes_RA)\simeq R\otimes_A(X\otimes_RA),\]
where the cofiber is taken in $\mathrm{CAlg}^{\mathrm{aug}}_R$. Here the augmentation of $X\otimes_RA$ is induced by the collapsing map $X\to *$ and the augmentation of $A$. When $R=\Ff$, we simply write $\odot$ for $\odot_{\Ff}$. Similarly, there is a functor $\odot_{\mathrm{Sp}}\colon\mathcal{S}_*\times\mathrm{Sp}\to\mathrm{Sp}$, given by sending a pair $(Z,X)$ to $\Sigma^{\infty}Z\otimes X$.

\begin{lem}\label{lem:reduce tensor}
	For an $\Ee_{\infty}$-ring $R$, let $X,Y\in\mathcal{S}_*$, $Z\in\mathcal{S}$ and $A,B\in\mathrm{CAlg}^{\mathrm{aug}}_R$. We have that
	\begin{enumerate}
		\item[$(1)$] there is an equivalence of spaces $\mathrm{Map}_{\mathrm{CAlg}^{\mathrm{aug}}_R}(X\odot_RA,B)\simeq\mathrm{Map}_{\mathcal{S}_*}(X,\mathrm{Map}_{\mathrm{CAlg}^{\mathrm{aug}}_R}(A,B))$;
		\item[$(2)$] there are equivalences $Z_+\odot_RA\simeq Z\otimes_RA$ and $(X\wedge Y)\odot_RA\simeq X\odot_R(Y\odot_RA)$ in $\mathrm{CAlg}^{\mathrm{aug}}_R$;
		\item[$(3)$] there is an equivalence $X\odot_A(Y\otimes_RA)\simeq(X\wedge Y)\otimes_RA$ in $\mathrm{CAlg}^{\mathrm{aug}}_R$.
	\end{enumerate}
\end{lem}
\begin{proof}
	By definition there is a pullback of spaces
	\[\xymatrix{
	\mathrm{Map}_{\mathrm{CAlg}^{\mathrm{aug}}_R}(X\odot_RA,B) \ar[d] \ar[r] & \mathrm{Map}_{\mathrm{CAlg}^{\mathrm{aug}}_R}(R,B)\simeq* \ar[d]\\
	\mathrm{Map}_{\mathrm{CAlg}^{\mathrm{aug}}_R}(X\otimes_RA,B) \ar[r] & \mathrm{Map}_{\mathrm{CAlg}^{\mathrm{aug}}_R}(A,B).}\]
	The right vertical map sends the unit map $R\to B$ to the zero map in $\mathrm{CAlg}^{\mathrm{aug}}_R$. Hence, to prove $(1)$, it suffices to show that $\mathrm{Map}_{\mathrm{CAlg}^{\mathrm{aug}}_R}(X\otimes_RA,B)\simeq\mathrm{Map}_{\mathcal{S}}(X,\mathrm{Map}_{\mathrm{CAlg}^{\mathrm{aug}}_R}(A,B))$. Again, by definition, the following diagram is a pullback
	\[\xymatrix{
	\mathrm{Map}_{\mathrm{CAlg}^{\mathrm{aug}}_R}(X\otimes_RA,B) \ar[d] \ar[r] & \{*\} \ar[d]\\
	\mathrm{Map}_{\mathrm{CAlg}_R}(X\otimes_RA,B) \ar[r] & \mathrm{Map}_{\mathrm{CAlg}_R}(X\otimes_RA,R).}\]
	The first equivalence then follows from \cite[Corollary 4.4.4.9]{HTT}. The second equivalence follows from \cite[Corollary 2.40]{RSV22}. Moreover, by $(1)$, there is an equivalence
	\begin{equation*}
		\begin{split}
			\mathrm{Map}_{\mathrm{CAlg}^{\mathrm{aug}}_R}((X\wedge Y)\odot_RA,B) & \simeq\mathrm{Map}_{\mathcal{S}_*}(X\wedge Y,\mathrm{Map}_{\mathrm{CAlg}^{\mathrm{aug}}_R}(A,B))\\
			& \simeq\mathrm{Map}_{\mathcal{S}_*}(X,\mathrm{Map}_{\mathcal{S}_*}(Y,\mathrm{Map}_{\mathrm{CAlg}^{\mathrm{aug}}_R}(A,B)))\\
			& \simeq\mathrm{Map}_{\mathcal{S}_*}(X,\mathrm{Map}_{\mathrm{CAlg}^{\mathrm{aug}}_R}(Y\odot_R A,B))\\
			& \simeq\mathrm{Map}_{\mathrm{CAlg}^{\mathrm{aug}}_R}(X\odot_R(Y\odot_R A),B).
		\end{split}
	\end{equation*}
	Hence the third equivalence follows from the Yoneda lemma. Finally, $(2)$ implies that
	\[X\odot_A(Y\otimes_RA)\simeq X\odot_A(Y\odot_A(A\otimes_R A))\simeq(X\wedge Y)\odot_A(A\otimes_R A)\simeq(X\wedge Y)\otimes_RA,\]
	where the first and third equivalences follow from the definition.
\end{proof}

Next, since $S^1$ is equivalent to the pushout of the span $*\leftarrow S^0\rightarrow*$, the equivalence \eqref{eq:-oR1} implies that $S^1\otimes\Ff\simeq\THH(\Ff)$. A well-known calculation of B\"okstedt implies that $\pi_*(S^1\otimes\Ff)\cong\Ff[\mu]$ with $|\mu|=2$; see \cite[Theorem IV.4.4]{NS18}. Using the equivalence \eqref{eq:-oR1} again, we obtain an equivalence of $\Ee_{\infty}$-rings $S^2\otimes\Ff\simeq\Ff\otimes_{S^1\otimes\Ff}\Ff$. Hence \cite[Proposition 3.6]{Ang08} implies that there is an isomorphism $\pi_*(S^2\otimes\Ff)\cong\Lambda_{\Ff}(\sigma\mu)$, where $\Lambda_{\Ff}(\sigma\mu)$ is the exterior algebra over $\Ff$ with generator $\sigma\mu$. \cite[Proposition 2.1]{DLR18} then gives the following lemma which plays an important role in Section \ref{sec3}.

\begin{lem}\label{lem:S2oFp}
	There is an equivalence of augmented $\Ee_{\infty}$-$\Ff$-algebras $S^2\otimes\Ff\simeq \Ff\oplus\Sigma^3\Ff$, where $\Ff\oplus\Sigma^3\Ff$ is the trivial square-zero extension of $\Ff$ by $\Sigma^3\Ff$; see \cite[\S7.4.1]{HA}.
\end{lem}

We end this section with two lemmas which will be used later.

\begin{lem}\label{lem:connect}
	Let $f\colon R\to S$ be a map of connective $\Ee_{\infty}$-rings such that $\pi_0(f)$ is an isomorphism. A bounded below $R$-module $M$ is zero if and only if $M\otimes_RS$ is zero.
\end{lem}
\begin{proof}
	 Let $M$ be a nonzero bounded below $R$-module, and let $k$ be the least integer such that $\pi_k(M)$ is nonzero. Then $\pi_k(M\otimes_RS)\cong\pi_k(M)\otimes_{\pi_0(R)}\pi_0(S)\cong\pi_k(M)$ is nonzero, which implies that $M\otimes_RS$ is nonzero.
\end{proof}

\begin{lem}\label{lem:Lconnect}
	Let $R$ be a connective $\Ee_{\infty}$-ring, and let $f\colon A\to B$ be a map of connective augmented $\Ee_{\infty}$-$R$-algebras such that both augmentations induce isomorphisms on the zeroth homotopy groups. If $R\otimes_AL_{A/R}\to R\otimes_BL_{B/R}$ is an equivalence, then $f$ is an equivalence.
\end{lem}
\begin{proof}
	By \cite{HA}, there is a cofiber sequence of $B$-modules
	\[B\otimes_AL_{A/R}\longrightarrow L_{B/R}\longrightarrow L_{B/A}.\]
	Hence the cofiber of $R\otimes_AL_{A/R}\to R\otimes_BL_{B/R}$ is $R\otimes_BL_{B/A}$. Since $L_{B/A}$ is connective by \cite[Proposition 7.4.3.9(1)]{HA}, Lemma \ref{lem:connect} implies that $L_{B/A}$ is zero. Hence $f$ is an equivalence by \cite[Corollary 7.4.3.4]{HA}.
\end{proof}

\section{The equivalence between $T^2\otimes\Ff$ and $(S^1\vee S^1\vee S^2)\otimes\Ff$}\label{sec3}
Let $p\colon T^2\to S^2$ be the map obtained by collapsing the $1$-skeleton of $T^2$. In this section, we prove that there is an equivalence of $\Ee_{\infty}$-rings $T^2\otimes\Ff\simeq(S^1\vee S^1\vee S^2)\otimes\Ff$ by constructing a section of $p\colon T^2\otimes\Ff\to S^2\otimes\Ff$. Here, for brevity, we still write $p$ for $p\otimes\Ff$. This is the key step in the proof of Theorem \ref{thm2}.

Let $R$ an $\Ee_{\infty}$-ring. Since $\Omega^{\infty}\colon\mathrm{Sp}\to\mathcal{S}$ is lax symmetric monoidal, $\Omega^{\infty}R$ is an $\Ee_{\infty}$-algebra in $\mathcal{S}$. Hence $\mathrm{GL}_1(R):=\Omega^{\infty}R\times_{\pi_0(R)}\pi_0(R)^{\times}$ is a grouplike $\Ee_{\infty}$-space. The corresponding connective spectrum is denoted by $gl_1(R)$ and is called the spectrum of units of $R$; see \cite{ABG+14} for more details. Now, base change along the unit map $\Ss\to\Ff$ gives an equivalence
\[\mathrm{Map}_{\mathrm{CAlg}_{\Ff}}(\Ff[K(\Zz,3)],T^2\otimes\Ff)\simeq\mathrm{Map}_{\mathrm{CAlg}(\mathrm{Sp})}(\Ss[K(\Zz,3)],T^2\otimes\Ff)\simeq\mathrm{Map}_{\mathrm{Sp}}(\Sigma^3\Zz,gl_1(T^2\otimes\Ff)),\]
by \cite[Theorem 5.2]{ABG+14}. We will construct a map of augmented $\Ee_{\infty}$-$\Ff$-algebras $\alpha\colon S^2\otimes\Ff\to\Ff[K(\Zz,3)]$ and a map of spectra $\beta\colon \Sigma^3\Zz\to gl_1(T^2\otimes\Ff)$ such that the composition
\[S^2\otimes\Ff\xrightarrow{\ \alpha \ }\Ff[K(\Zz,3)]\xrightarrow{\ \widetilde{\beta}\ }T^2\otimes\Ff\xrightarrow{\ p \ }S^2\otimes\Ff\]
is an equivalence, where $\widetilde{\beta}$ corresponds to $\beta$ under the above equivalence. Then $\widetilde{\beta}\circ\alpha\circ(p\circ\widetilde{\beta}\circ\alpha)^{-1}$ is a section of $p$.

\subsection{The construction of $\alpha$}
We begin by constructing the $\Ee_{\infty}$-map $\alpha$.
\begin{lem}\label{lem:[]odotZ}
	Let $Z$ be a pointed space and $X$ be a connective spectrum. There is an equivalence of augmented $\Ee_{\infty}$-$\Ff$-algebra
	\[Z\odot\Ff[\Omega^{\infty}X]\simeq\Ff[\Omega^{\infty}(Z\odot_{\mathrm{Sp}} X)].\]
\end{lem}
\begin{proof}
	Lemma \ref{lem:reduce tensor} and \cite[Theorem 5.2]{ABG+14} imply that there is an equivalence of spaces
	\begin{equation*}
		\begin{split}
			\mathrm{Map}_{\mathrm{CAlg}^{\mathrm{aug}}_{\Ff}}(Z\odot\Ff[\Omega^{\infty}X],A) & \simeq\mathrm{Map}_{\Ss_*}(Z,{\mathrm{Map}_{\mathrm{CAlg}^{\mathrm{aug}}_{\Ff}}}(\Ff[\Omega^{\infty}X],A))\\
			& \simeq\mathrm{Map}_{\Ss_*}\left(Z,\mathrm{Map}_{\mathrm{Sp}}(X,\mathrm{fib}(gl_1(A)\to gl_1(\Ff)))\right)\\
			& \simeq\mathrm{Map}_{\mathrm{Sp}}\left(Z\odot_{\mathrm{Sp}} X,\mathrm{fib}(gl_1(A)\to gl_1(\Ff))\right)\\
			& \simeq\mathrm{Map}_{\mathrm{CAlg}^{\mathrm{aug}}_{\Ff}}(\Ff[\Omega^{\infty}(Z\odot_{\mathrm{Sp}}X)],A)
		\end{split}
	\end{equation*}
	for any augmented $\Ee_{\infty}$-$\Ff$-algebra $A$. Hence the desired equivalence follows from the Yoneda lemma.
\end{proof}

\begin{prop}\label{prop:alpha}
	There is a map of augmented $\Ee_{\infty}$-$\Ff$-algebras $\alpha\colon S^2\otimes\Ff\to\Ff[K(\Zz,3)]$ such that $\pi_3(\alpha)$ is an isomorphism. 
\end{prop}
\begin{proof}
	The unit map $\eta\colon\Ss\to\Zz$ induces a map of augmented $\Ee_{\infty}$-$\Ff$-algebras $a\colon\Ff\otimes\Ff\to\Ff\otimes_{\Zz}\Ff$, where $\Ff$-algebra structures are induced by inclusions of the second factors. We take
	\[\alpha:=S^2\odot a\colon S^2\odot(\Ff\otimes\Ff)\longrightarrow S^2\odot(\Ff\otimes_{\Zz}\Ff).\]
	Indeed, by Lemma \ref{lem:reduce tensor}, we obtain equivalences of augmented $\Ee_{\infty}$-$\Ff$-algebras
	\begin{equation*}
		\begin{split}
			S^2\odot(\Ff\otimes\Ff) & \simeq S^1\odot(S^1\odot(\Ff\otimes\Ff))\simeq S^1\odot(\Ff\otimes_{\Ff\otimes\Ff}\Ff)\\
			& \simeq S^1\odot(S^1\otimes\Ff)\simeq \Ff\otimes_{S^1\otimes\Ff}\Ff\simeq S^2\otimes\Ff,
		\end{split}
	\end{equation*}
	since $S^1$ is the pushout of the span $*\leftarrow S^0\rightarrow*$, and $*\odot(\Ff\otimes\Ff)\simeq\Ff$. On the other hand, since the underlying spectra of $\Ff[K(\Zz,1)]$ and $\Ff\otimes_{\Zz}\Ff$ are both equivalent to $\Ff\oplus\Sigma\Ff$, it follows from \cite[Proposition 2.1]{DLR18} that $\Ff[K(\Zz,1)]$ and $\Ff\otimes_{\Zz}\Ff$ are equivalent as augmented $\Ee_{\infty}$-$\Ff$-algebras. Hence, by Lemma \ref{lem:[]odotZ}, we obtain that
	\[S^2\odot(\Ff\otimes_{\Zz}\Ff)\simeq S^2\odot\Ff[K(\Zz,1)]\simeq\Ff[K(\Zz,3)].\]
	
	It remains to show that $\pi_3(\alpha)$ is an isomorphism. A similar argument as above shows that we can identify $\alpha$ as the natural map $S^2\otimes\Ff\to S^2\otimes_{\Zz}\Ff$ induced by $\eta$. It is well-known that, with both factors fixed, taking bar construction raises the connectivity of the base map by at least one. Hence it suffices to prove that the map $f\colon\Ff\otimes\Ff\to\Ff\otimes_{\Zz}\Ff$ is $2$-connective. Since the map $g\colon\Zz\otimes\Ff\to\Ff$ admits a retract $\Ss\otimes\Ff\xrightarrow{\eta\otimes id}\Zz\otimes\Ff$, it fiber is equivalent to $\mathrm{cofib}(\Ss\to\Zz)\otimes\Ff$ which is $2$-connective. Since $f$ is equivalent to $\Ff\otimes_{\Zz}g$, the fiber of $f$ is also $2$-connective. In other words, $f$ is $2$-connective.
\end{proof}

\subsection{The construction of $\beta$}
Now, we construct the map $\beta$. Let $ku$ be the connective complex $K$-theory whose homotopy group is $\pi_*(ku)\cong\Zz[u]$ with $|u|=2$, and denote $\tau_{\geq2}ku$ by $bu$. The map of connective spectra $\beta$ is taken to be the composition of the maps
\[b_1\colon\Sigma^3\Zz\to BC_p\odot_{\mathrm{Sp}}bu,\qquad b_2\colon BC_p\odot_{\mathrm{Sp}}bu\to gl_1(T^2\otimes\Ff),\]
which we will construct in this subsection. First, we construct the map $b_1$. Let $\pi\colon\Zz\to\Ff$ be the canonical quotient map.

\begin{lem}\label{lem:b1}
	There is a map of spectra $b_1\colon\Sigma^3\Zz\to BC_p\odot_{\mathrm{Sp}}bu$. Moreover, $\pi_3(b_1)=\pi$ under the identification $\pi_3(\Sigma^3\Zz)\cong\Zz$ and $\pi_3(BC_p\odot_{\mathrm{Sp}}bu)\cong\Ff$.
\end{lem}
\begin{proof}
	For the trivial $C_p$-action on $ku$, there is a cofiber sequence
	\[ku\otimes\Sigma^{\infty}_+BC_p\longrightarrow ku^{hC_p}\longrightarrow ku^{tC_p}.\]
	Moreover, since $ku$ is complex oriented, there is a Gysin exact sequence
	\[0=ku^{-1}(\mathbb{C}P^{\infty})\longrightarrow ku^{-1}(BC_p)\longrightarrow ku^{-2}(\mathbb{C}P^{\infty})\xrightarrow{\ [p](t)\ }ku^0(\mathbb{C}P^{\infty}).\]
	Hence $ku^{-1}(BC_p)\cong\pi_1(ku^{hC_p})$ is zero, which implies that the boundary map $\pi_2(ku^{tC_p})\to\pi_1(ku\otimes\Sigma^{\infty}_+BC_p)$ is surjective. Since the canonical map $ku\to\tau_{\leq0}ku\simeq \Zz$ is $2$-connective, there is an isomorphism
	\[\pi_1(ku\otimes\Sigma^{\infty}_+BC_p)\cong H_1(BC_p;\Zz)\cong\Ff.\]
	Therefore, we can choose a map $f\colon\Ss^2\to ku^{tC_p}$ whose image in $\Ff$ is $1$. By \cite[Theorem 13.5]{GM95}, there is a map $g\colon\Sigma^2(\Zz_p)^{p-1}\to ku^{tC_p}$, which induces an isomorphism $(\Zz_p)^{p-1}\cong\pi_2(ku^{tC_p})$. Hence we can further choose a map $h\colon\Sigma^2\Zz\to\Sigma^2(\Zz_p)^{p-1}$ whose image is sent to $f$ under the identification
	\[[\Zz,(\Zz_p)^{p-1}]_{\mathrm{Mod}_{\Zz}}\cong\pi_2(\Sigma^2(\Zz_p)^{p-1})\xrightarrow{\ \cong \ }\pi_2(ku^{tC_p}).\]
	Composing $g\circ h$ with the boundary map of the cofiber sequence above, we obtain a map 
	\[b_1^{\prime}\colon\Sigma\Zz\longrightarrow ku\otimes\Sigma^{\infty}_+BC_p\longrightarrow ku\otimes\Sigma^{\infty}BC_p\simeq BC_p\odot_{\mathrm{Sp}}ku.\]
	The map $b_1$ is taken to be $\Sigma^2b_1^{\prime}$, since $\Sigma^2ku\simeq bu$ by the Bott periodicity. Moreover, by our choice, $\pi_3(b_1)=\pi$ under the above identification.
\end{proof}

Next, we construct the map $b_2$. For this, we show that there is a $BC_p$-action on $S^1\otimes\Ff$ extending the canonical $S^1$-action on $S^1\otimes\Ff$. Since $C_p$ is isomorphic to $\Ff$ as abelian groups, we also denote the canonical quotient map $\Zz\to C_p$ by $\pi$. We have the following proposition.

\begin{prop}\label{prop:BCp-action}
	There is a $BC_p$-action on $S^1\otimes\Ff$ in the category $\mathrm{CAlg}(\mathrm{Sp})$ such that the canonical $S^1$-action on $S^1\otimes\Ff$ is induced by restricting along the map $S^1\simeq B\Zz\xrightarrow{B\pi} BC_p$.
\end{prop}
\begin{proof}
	Let $f\colon EC_p\to BC_p$ be the universal principal $C_p$-bundle such that $EC_p$ admits a group structure\footnote{For example, take $EC_p$ to be the geometric realization of $[n]\mapsto C_P^{n+1}$.}, and let $F\colon B(EC_p)\to\mathrm{Sp}$ be the constant functor with value $\Zz_p$. Since the fiber of $Bf$ is $BC_p$, we have that
	\[(Bf)_!(F)(*)=(\Zz_p)_{hC_p},\qquad (Bf)_*(F)(*)=\Zz_p^{hC_p},\]
	where $*$ is the unique object of $B^2C_p$. Moreover, the norm map gives a natural transformation $\mathrm{Nm}\colon (Bf)_!\Longrightarrow (Bf)_*$. Set
	\[G:=\mathrm{cofib}((Bf)_!F\xrightarrow{\mathrm{Nm}}(Bf)_*F)\colon B^2C_p\longrightarrow\mathrm{Sp}.\]
	By \cite[Corollary I.3.9]{NS18}, $G$ lifts to a functor $B^2C_p\to\mathrm{CAlg}(\mathrm{Sp})$ which is still denoted by $G$.
	
	Now, the short exact sequence $0\to C_p\to S^1\to S^1/C_p\to0$ induces a principal $BC_p$-bundle $BC_p\to BS^1\xrightarrow{q} B(S^1/C_p)$. Hence there is a classifying map $h\colon B(S^1/C_p)\to B^2C_p$ and a pullback 
	\[\xymatrix{
	BS^1 \ar[d]^{q} \ar[r]^{\widetilde{h}} & B(EC_p) \ar[d]^{Bf}\\
	B(S^1/C_p) \ar[r]^{h} & B^2C_p.}\]
	By Remark 4.2.3 and Proposition 4.3.3 in \cite{HL13}, there is an equivalence of functors
	\[h^*G\simeq h^*(\mathrm{cofib}((Bf)_!F\xrightarrow{\mathrm{Nm}}(Bf)_*F))\simeq \mathrm{cofib}(q_!\widetilde{h}^*F\xrightarrow{\mathrm{Nm}}q_*\widetilde{h}^*F).\]
	Hence we can identify $h^*G$ with $\Zz_p^{tC_p}$ equipped with the residual $S^1/C_p$-action. Since there is an $S^1\simeq S^1/C_p$-equivariant equivalence of $\Ee_{\infty}$-rings $S^1\otimes\Ff\simeq\tau_{\geq0}\Zz_p^{tC_p}$ by \cite[Corollary IV.4.13]{NS18}, $G$ induces a $BC_p$-action on $S^1\otimes\Ff$ which restricts to the canonical $S^1$-action on $S^1\otimes\Ff$. Moreover, since $\Omega h$ classifies $\Omega q$, it is equivalent to $B\pi$.
\end{proof}

\begin{rem}
	We can replace $\Ff$ by any perfect $\Ff$-algebra in this proposition. To see this, let $k$ be a perfect $\Ff$-algebra and $\mathbb{W}(k)$ be the $p$-complete spherical Witt vectors of $k$; see \cite[\S2.1]{BSY22}. By \cite[Proposition 2.4]{BSY22}, there is an equivalence $k\simeq\mathbb{W}(k)\otimes\Ff$. Since $S^1\otimes\Ff$ is an $\Ff$-module, this equivalence and \cite[Remark 2.2]{KN22} implies that the composition
	\[S^1\otimes k\simeq S^1\otimes(\mathbb{W}(k)\otimes\Ff)\simeq (S^1\otimes\mathbb{W}(k))\otimes(S^1\otimes\Ff)\xrightarrow{\epsilon\otimes id}\mathbb{W}(k)\otimes(S^1\otimes\Ff)\]
	is an $S^1$-equivariant equivalence, where $\epsilon$ is induced by the map $S^1\to*$.
\end{rem}

\begin{lem}\label{lem:b2}
	There is a map of spectra $c\colon bu\to gl_1(S^1\otimes\Ff)$. Moreover, the image of $u\in\pi_2(bu)$ is nonzero.
\end{lem}
\begin{proof}
	Choose a nontrivial one-dimensional complex representation $\xi$ of $C_p$, and let
	\[c\colon bu\to gl_1(\Zz_p^{tC_p})\]
	be the Euler--Tate map of \cite[Definition 2.7]{SK25} associated to $\mathbb{C}_{\mathrm{triv}}\oplus\xi$ and the canonical $\Ee_{\infty}$-map $\mathrm{MU}\to (\tau_{\leq0}\mathrm{MU})_p\simeq\mathbb\Zz_p$. By \cite[Corollary IV.4.13]{NS18}, there is an equivalence $S^1\otimes\Ff\simeq\tau_{\geq0}\Zz_p^{tC_p}$, which implies that $gl_1(S^1\otimes\Ff)\simeq gl_1(\Zz_p^{tC_p})$. Hence we can identify $c$ as a map from $bu$ to $gl_1(S^1\otimes\Ff)$. Let $L$ be the tautological line bundle on $\mathbb{C}P^1$ and $f\colon\mathbb{C}P^1\to BU$ be the classifing map of $L-1$. By \cite[Proposition 2.8]{SK25}, the composition
	\[\Sigma^{\infty}_+\mathbb{C}P^1\xrightarrow{\ \widetilde{f}\ }bu\xrightarrow{\ c \ }gl_1(\Zz_p^{tC_p})\]
	represents $e(L\otimes\xi)/e(\xi)=1+e(\xi)^{-1}\cdot e(L)$ in $[\Sigma^{\infty}_+\mathbb{C}P^1,gl_1(\Zz_p^{tC_p})]\cong\pi_0(gl_1(\Zz_p^{tC_p}))\oplus\pi_2(gl_1(\Zz_p^{tC_p}))$, where $\widetilde{f}$ is adjoint to $f$. Since $u\in\pi_2(bu)$ is represented by the map $\Sigma^{\infty}\mathbb{C}P^1\hookrightarrow\Sigma^{\infty}_+\mathbb{C}P^1\xrightarrow{\widetilde{f}}bu$, the image of $u$ is nonzero in $\pi_2(gl_1(\Zz_p^{tC_p}))\cong\pi_2(gl_1(S^1\otimes\Ff))$.
\end{proof}

Composing $c$ with $gl_1(i_1\otimes\Ff)$ gives a map $bu\to gl_1(T^2\otimes\Ff)$, where $i_1\colon S^1\to S^1\times S^1=T^2$ is the inclusion of the first $S^1$-factor. By Proposition \ref{prop:BCp-action}, there is a $BC_p$-action on $gl_1(T^2\otimes\Ff)$ obtained by applying $gl_1(S^1\otimes(-))$ to $S^1\otimes\Ff$. Hence we obtain a map
\[BC_p\longrightarrow\mathrm{Map}_{\mathrm{Sp}}(gl_1(T^2\otimes\Ff),gl_1(T^2\otimes\Ff))\xrightarrow{(gl_1(i_1\otimes\Ff)\circ c)^*}\mathrm{Map}_{\mathrm{Sp}}(bu,gl_1(T^2\otimes\Ff)),\]
which sends the base point of $BC_p$ to $gl_1(i_1\otimes\Ff)\circ c$. Since $\mathrm{Map}_{\mathrm{Sp}}(bu,gl_1(T^2\otimes\Ff))$ is an $\Ee_{\infty}$-group\footnote{For any spectra $X,Y$, $\mathrm{Map}_{\mathrm{Sp}}(X,Y)$ is an $\Ee_{\infty}$-group, since it is equivalent to $\Omega^{\infty}\mathrm{map}(X,Y)$. Here $\mathrm{map}(X,Y)$ is the mapping spectrum of $X$ and $Y$.}, subtracting $gl_1(i_1\otimes\Ff)\circ c$ gives a map of pointed spaces. We take $b_2$ to be its adjoint under the following equivalence
\[\mathrm{Map}_{\mathcal{S}_*}(BC_p,\mathrm{Map}_{\mathrm{Sp}}(bu,gl_1(T^2\otimes\Ff)))\simeq\mathrm{Map}_{\mathrm{Sp}}(BC_p\odot_{\mathrm{Sp}}bu,gl_1(T^2\otimes\Ff)).\]

Consequently, we obtain the desired map $\beta\colon \Sigma^3\Zz\xrightarrow{b_1}BC_p\odot_{\mathrm{Sp}}bu\xrightarrow{b_2}gl_1(T^2\otimes\Ff)$. Moreover, base change along the unit map $\Ss\to\Ff$ gives an equivalence
	\[\mathrm{Map}_{\mathrm{CAlg}_{\Ff}}(\Ff[K(\Zz,3)],\Ff)\simeq\mathrm{Map}_{\mathrm{CAlg}(\mathrm{Sp)}}(\Ss[K(\Zz,3)],\Ff)\simeq\mathrm{Map}_{\mathrm{Sp}}(\Sigma^3\Zz,gl_1(\Ff)).\]
	Since $gl_1(\Ff)\simeq\Ff^{\times}$ is $0$-truncated, $\mathrm{Map}_{\mathrm{CAlg}_{\Ff}}(\Ff[K(\Zz,3)],\Ff)\simeq*$. In particular, the composition
	\[\Ff[K(\Zz,3)]\xrightarrow{\ \widetilde{\beta} \ }T^2\otimes\Ff\xrightarrow{\ \eta \ }\Ff\]
	is equivalent to the augmentation of $\Ff[K(\Zz,3)]$, where $\eta$ is the augmentation of $T^2\otimes\Ff$. That is, $\widetilde{\beta}$ is a map of augmented $\Ee_{\infty}$-$\Ff$-algebras.

\subsection{The equivalence $T^2\otimes\Ff\simeq(S^1\vee S^1\vee S^2)\otimes\Ff$}
Finally, we can prove that $T^2\otimes\Ff$ is equivalent to $(S^1\vee S^1\vee S^2)\otimes\Ff$. As stated at the beginning of this section, we first prove that $p$ admits a section. For this, we need the following lemma.

\begin{lem}\label{lem:p beta}
	The composition $\pi_3(p)\circ\pi_3(\widetilde{\beta})$ is nonzero.
\end{lem}
\begin{proof}
	First, we show that $\pi_3(gl_1(p))\circ\pi_3(\beta)$ is nonzero. Since $\Sigma^{\infty}BC_p$ is $1$-connective and $bu$ is $2$-connective, there is an isomorphism
	\[\pi_3(BC_p\odot_{\mathrm{Sp}}bu)\cong\pi_1(\Sigma^{\infty}BC_p)\otimes_{\Zz}\pi_2(bu)\cong\Ff.\]
	By Lemma \ref{lem:b1}, $\pi_3(b_1)$ sends $1\in\pi_3(\Sigma^3\Zz)$ to the generator of $\pi_3(BC_p\odot_{\mathrm{Sp}}bu)$
	\[\Ss^3\simeq\Ss^1\otimes\Ss^2\xrightarrow{\ \iota\otimes u\ }\Sigma^{\infty}BC_p\otimes bu=BC_p\odot_{\mathrm{Sp}}bu,\]
	where $\iota$ represents the generator of $\pi_1(\Sigma^{\infty}BC_p)\cong\Ff$. Hence it suffices to show that the composition
	\[\Ss^3\xrightarrow{\ \iota\otimes\mu \ }BC_p\odot_{\mathrm{Sp}}gl_1(S^1\otimes\Ff)\xrightarrow{id\odot_{\mathrm{Sp}}gl_1(i_1\otimes\Ff)}BC_p\odot_{\mathrm{Sp}}gl_1(T^2\otimes\Ff)\xrightarrow{gl_1(p)\circ m}gl_1(S^2\otimes\Ff)\]
	is nonzero, since Lemma \ref{lem:b2} implies that the image of $u\in\pi_2(bu)$ under $c$ is $a\mu\in\pi_2(S^1\otimes\Ff)$ for some $a\in\Ff^{\times}$. Here $m$ is the $BC_p$-action on $gl_1(T^2\otimes\Ff)$ given in the construction of $b_2$. Moreover, we have that
	\[m\circ(id\odot_{\mathrm{Sp}}gl_1(i_1\otimes\Ff))\circ(\iota\otimes\mu)\simeq m\circ(\iota\otimes id)\circ(id\otimes(gl_1(i_1\otimes\Ff)\circ\mu)).\]
	Since $\iota$ factors as $\Ss^1\to\Sigma^{\infty}S^1\to\Sigma^{\infty}BC_p$, it follows from Proposition \ref{prop:BCp-action} that we can replace the $BC_p$-action by the canonical $S^1$-action on the second $S^1$-factor, which is denoted $m^{\prime}$. That is, it suffices to show that the composition
	 \[f\colon\Ss^3\xrightarrow{\ id\otimes\mu \ }S^1\odot_{\mathrm{Sp}}gl_1(S^1\otimes\Ff)\xrightarrow{id\odot_{\mathrm{Sp}}gl_1(i_1\otimes\Ff)}S^1\odot_{\mathrm{Sp}}gl_1(T^2\otimes\Ff)\xrightarrow{gl_1(p)\circ m^{\prime}}gl_1(S^2\otimes\Ff)\]
	is nonzero. Let $x$ be the map $\Ss^2\xrightarrow{\mu}gl_1(S^1\otimes\Ff)\xrightarrow{gl_1(i_1\otimes\Ff)}gl_1(T^2\otimes\Ff)$. Then $f$ is adjoint to
	\[S^1\xrightarrow{\rho-id}\mathrm{Map}_{\mathrm{Sp}}(gl_1(T^2\otimes\Ff),gl_1(T^2\otimes\Ff))\xrightarrow{\circ x}\mathrm{Map}_{\mathrm{Sp}}(\Ss^2,gl_1(T^2\otimes\Ff))\xrightarrow{gl_1(p)\circ}\mathrm{Map}_{\mathrm{Sp}}(\Ss^2,gl_1(S^2\otimes\Ff))\]
	by the construction of $b_2$, where $\rho$ is induced by the $S^1$-action on the second $S^1$-factor. Moreover, since $p\circ i_1$ factors through a point and $\mathrm{Map}_{\mathrm{Sp}}(\Ss^2,gl_1(\Ff))\simeq*$, the map
	\[g\colon S^1\xrightarrow{\rho}\mathrm{Map}_{\mathrm{Sp}}(gl_1(T^2\otimes\Ff),gl_1(T^2\otimes\Ff))\xrightarrow{\circ x}\mathrm{Map}_{\mathrm{Sp}}(\Ss^2,gl_1(T^2\otimes\Ff))\xrightarrow{gl_1(p)\circ}\mathrm{Map}_{\mathrm{Sp}}(\Ss^2,gl_1(S^2\otimes\Ff))\]
	is pointed and is equivalent to the adjoint of $f$.
	
	Let $h\colon S^1\times T^2\to T^2$ be the $S^1$-action on $T^2$ given by translating the second $S^1$-factor. Since the composition $S^1\times S^1\xrightarrow{id\times i_1}S^1\times T^2\xrightarrow{h} T^2\xrightarrow{p}S^1\wedge S^1$ is equivalent to the interchange of factors followed by the quotient map, Definition 2.5, Definition 2.6 and Proposition 8.5 in \cite{Vee18} imply that $g$ represents a nonzero element in $\pi_3(gl_1(S^2\otimes\Ff))\cong\pi_3(S^2\otimes\Ff)$. Finally, note that $gl_1(p)\circ\beta$ is equivalent to $gl_1(p\circ\widetilde{\beta})\circ\eta$, where $\eta\colon\Sigma^3\Zz\to gl_1(\Ff[K(\Zz,3)])$ is the unit map. Since $\pi_3(gl_1(p)\circ\beta)$ is nonzero, so is $\pi_3(gl_1(p\circ\widetilde{\beta}))$. In particular, $\pi_3(p\circ\widetilde{\beta})$ is also nonzero.
\end{proof}

\begin{cor}
	The map of augmented $\Ee_{\infty}$-$\Ff$-algebras $p$ admits a section.
\end{cor}
\begin{proof}
	Since $\pi_3(\alpha)$ is an isomorphism by Proposition \ref{prop:alpha} and $\pi_3(p\circ\widetilde{\beta})$ is nonzero by Lemma \ref{lem:p beta}, it follows from Lemma \ref{lem:S2oFp} that $\pi_3(p\circ\widetilde{\beta}\circ\alpha)$ is an isomorphism. Moreover, since $\pi_0(p\circ\widetilde{\beta}\circ\alpha)$ is the identity, Lemma \ref{lem:S2oFp} implies that $p\circ\widetilde{\beta}\circ\alpha$ is an equivalence of augmented $\Ee_{\infty}$-$\Ff$-algebras. Consequently, the map $\widetilde{\beta}\circ\alpha\circ(p\circ\widetilde{\beta}\circ\alpha)^{-1}$ is a section of $p$ in $\mathrm{CAlg}^{\mathrm{aug}}_{\Ff}$.
\end{proof}

Now, we can prove the main result of this section.

\begin{thm}\label{thm:T2}
	There is an equivalence of augmented $\Ee_{\infty}$-$\Ff$-algebras $T^2\otimes\Ff\simeq(S^1\vee S^1\vee S^2)\otimes\Ff$.
\end{thm}
\begin{proof}
	Let $i_2\colon S^1\to S^1\times S^1=T^2$ be the inclusion of the second $S^1$-factor. Since the coproduct of $S^1\otimes\Ff$, $S^1\otimes\Ff$ and $S^2\otimes\Ff$ in $\mathrm{CAlg}^{\mathrm{aug}}_{\Ff}$ is $(S^1\vee S^1\vee S^2)\otimes\Ff$, the maps $i_1\otimes\Ff$, $i_2\otimes\Ff$ and $\widetilde{\beta}\circ\alpha\circ(p\circ\widetilde{\beta}\circ\alpha)^{-1}$ give a map of augmented $\Ee_{\infty}$-$\Ff$-algebras $(S^1\vee S^1\vee S^2)\otimes\Ff\to T^2\otimes\Ff$. Base change along the augmentation $\epsilon\colon(S^1\vee S^1)\otimes\Ff\to\Ff$ gives a map
	\[S^2\otimes\Ff\simeq\Ff\otimes_{(S^1\vee S^1)\otimes\Ff}(S^1\vee S^1\vee S^2)\otimes\Ff\to\Ff\otimes_{(S^1\vee S^1)\otimes\Ff}T^2\otimes\Ff\simeq S^2\otimes\Ff,\]
	which is equivalent to 
	\[S^2\otimes\Ff\xrightarrow{\widetilde{\beta}\circ\alpha\circ(p\circ\widetilde{\beta}\circ\alpha)^{-1}}T^2\otimes\Ff\xrightarrow{\ \ p\ \ }S^2\otimes\Ff.\]
	Since all spectra above are connective and $\pi_0(\epsilon)$ is an isomorphism, Lemma \ref{lem:connect} implies that $(S^1\vee S^1\vee S^2)\otimes\Ff\to T^2\otimes\Ff$ is an equivalence. 
\end{proof}

\section{The proof of Theorem \ref{thm2}}\label{sec4}
In this section, we fix a connected pointed space $X$ and prove Theorem \ref{thm2}. The proof proceeds by constructing a map of augmented $\Ee_{\infty}$-$\Ff$-algebras
\[\gamma_X\colon X\otimes\Ff\longrightarrow(\bigvee_{n\geq1}\bigvee_{b_n(X)} S^n)\otimes \Ff=:A\]
and showing that the map $\Ff\otimes_{X\otimes\Ff}L_{X\otimes\Ff/\Ff}\to\Ff\otimes_AL_{A/\Ff}$ induced by $\gamma_X$ is an equivalence. Then it follows from Lemma \ref{lem:Lconnect} that $\gamma_X$ is an equivalence.

Since $\Ff$ is a field, there is an isomorphism
\[H^n(X;H_n(X;\Ff))\cong[X,K(H_n(X;\Ff),n)]\cong\mathrm{Hom}_{\Ff}(H_n(X;\Ff),H_n(X;\Ff)).\]
Let $u_n\colon X\to K(H_n(X;\Ff),n)$ be the map corresponding to the identity of $H_n(X;\Ff)$. Then we obtain a map
\[u\colon X\otimes\Ff\xrightarrow{\left(\prod_{n}u_n\right)\otimes\Ff}\left(\prod_{n\geq1}K(H_n(X;\Ff),n)\right)\otimes\Ff.\]
The desired map $\gamma_X$ is taken to be the composition of $u$ and the map
\[v\colon\left(\prod_{n\geq1}K(H_n(X;\Ff),n)\right)\otimes\Ff\longrightarrow A\]
constructed below. 

\subsection{The construction of $v$}
To construct the map $v$, we first consider the case when $X$ is an Eilenberg--MacLane space, and then assemble the resulting maps.

\begin{lem}\label{lem:vn}
	There is a map of augmented $\Ee_{\infty}$-$\Ff$-algebras
	\[v_n\colon K(\Ff,n)\otimes\Ff\longrightarrow S^n\otimes\Ff\]
	such that $v_n\circ(u_n\otimes\Ff)\simeq id$.
\end{lem}
\begin{proof}
	For $n=1$, Proposition \ref{prop:BCp-action} and the unit map $\eta\colon\Ff\to S^1\otimes\Ff$ give a map of spaces
	\[BC_p\longrightarrow\mathrm{Map}_{\mathrm{CAlg}(\mathrm{Sp})}(S^1\otimes\Ff,S^1\otimes\Ff)\xrightarrow{\ \circ\eta \ }\mathrm{Map}_{\mathrm{CAlg}(\mathrm{Sp})}(\Ff,S^1\otimes\Ff).\]
	We take $v_1\colon K(\Ff,1)\otimes\Ff\simeq BC_p\otimes\Ff\to S^1\otimes\Ff$ to be its adjoint.
	Since $K(\Ff,1)$ is connected, we have that
	\[\mathrm{Map}_{\mathrm{CAlg}(\mathrm{Sp})}(K(\Ff,1)\otimes\Ff,\Ff)\simeq\mathrm{Map}_{\mathrm{CAlg}(\mathrm{Sp})}(\tau_{\leq0}(K(\Ff,1))\otimes\Ff,\Ff)\simeq\mathrm{Map}_{\mathrm{CAlg}(\mathrm{Sp})}(\Ff,\Ff)\simeq*,\] 
	which implies that $v_1$ is a map of augmented $\Ee_{\infty}$-$\Ff$-algebras. Moreover, Proposition \ref{prop:BCp-action} implies that the adjoint of the map
	\[S^1\longrightarrow BC_p\longrightarrow\mathrm{Map}_{\mathrm{CAlg}(\mathrm{Sp})}(S^1\otimes\Ff,S^1\otimes\Ff)\xrightarrow{\ \circ\eta \ }\mathrm{Map}_{\mathrm{CAlg}(\mathrm{Sp})}(\Ff,S^1\otimes\Ff)\]
	is the identity of $S^1\otimes\Ff$. Hence the composition $v_1\circ u_1$ is the identity.
	
	Next, suppose that $n\geq2$. By Proposition \ref{prop:alpha} and its proof, the composition 
	\[S^2\otimes\Ff\xrightarrow{\ \alpha \ }\Ff[K(\Zz,3)]\xrightarrow{\Ff[K(\pi,3)]}\Ff[K(\Ff,3)],\]
	induces an equivalence of augmented $\Ee_{\infty}$-$\Ff$-algebras $\alpha^{\prime}\colon S^2\otimes\Ff\to\tau_{\leq3}(\Ff[K(\Ff,3)])$, since $S^2\otimes\Ff\simeq\Ff\oplus\Sigma^3\Ff$ by Lemma \ref{lem:S2oFp} and there are isomorphisms
	\[\pi_3(\Ff[K(\Ff,3)])\cong H_3(K(\Ff,3);\Ff)\cong H_3(K(\Zz,3);\Ff)\cong\pi_3(\Ff[K(\Zz,3)]).\]
	Set $v_n^{\prime}$ to be the composition 
	\[\Ff[K(\Ff,n+1)]\simeq S^{n-2}\odot\Ff[K(\Ff,3)]\to S^{n-2}\odot\tau_{\leq3}\Ff[K(\Ff,3)]\xrightarrow{S^{n-2}\odot(\alpha^{\prime})^{-1}} S^{n-2}\odot(S^2\otimes\Ff)\simeq S^n\otimes\Ff,\]
	where the first map is induced by the truncation map. 
	
	Moreover, applying $K(\Ff,n)\odot-$ to the composition
	\begin{equation}\label{eq:ff to fk}
		\Ff\otimes\Ff\longrightarrow\Ff\otimes_{\Zz}\Ff\simeq\Ff[K(\Zz,1)]\xrightarrow{\Ff[K(\pi,1)]}\Ff[K(\Ff,1)],
	\end{equation}
	we obtain a map of augmented $\Ee_{\infty}$-$\Ff$-algebras $K(\Ff,n)\otimes\Ff\to\Ff[\Omega^{\infty}(\Sigma^{\infty}K(\Ff,n)\otimes\Sigma\Ff)]$ by Lemma \ref{lem:[]odotZ}. Since $\pi_k(\Omega^{\infty}(\Sigma^{\infty}K(\Ff,n)\otimes\Sigma\Ff))\cong\widetilde{H}_{k-1}(K(\Ff,n);\Ff)$ and $K(\Ff,n)$ is $(n-1)$-connected, we obtain that $\tau_{\leq n+1}(\Omega^{\infty}(\Sigma^{\infty}K(\Ff,n)\otimes\Sigma\Ff))\simeq K(\Ff,n+1)$. In particular, the truncation map induces a map of augmented $\Ee_{\infty}$-$\Ff$-algebras $f\colon K(\Ff,n)\otimes\Ff\to\Ff[K(\Ff,n+1)]$.
	
	We take $v_n$ to be the composition of $f$ and $v_n^{\prime}$. Applying $\iota_n\odot-$ to the map \eqref{eq:ff to fk} and using the truncation maps, we obtain the following commutative diagram
	\[\xymatrix{
	S^n\otimes\Ff \ar[d]^{u_n\otimes\Ff} \ar[r]^{g_n} & \Ff[K(\Ff,n+1)] \ar[d] \ar[r]^{\simeq} & \Ff[K(\Ff,n+1)] \ar[d]^{\simeq}\\
	K(\Ff,n)\otimes\Ff  \ar[r] & \Ff[\Omega^{\infty}(\Sigma^{\infty}K(\Ff,n)\otimes\Sigma\Ff)] \ar[r] & \Ff[K(\Ff,n+1)],}\]
	where $\iota_n$ represents $1\in\pi_n(K(\Ff,n))$ and $g_n$ is obtained by applying $S^n\odot-$ to the map \eqref{eq:ff to fk}. In particular, $v_n\circ(u_n\otimes\Ff)\simeq v_n^{\prime}\circ f\circ(u_n\otimes\Ff)\simeq v_n^{\prime}\circ g_n\simeq S^{n-2}\odot(v_2^{\prime}\circ g_2)\simeq id$ by the definition of $\alpha_n^{\prime}$ and $g_n$. 
\end{proof}

For $n\geq1$, let $K_{\leq n}$ be  $\prod_{1\leq k\leq n}K(H_k(X;\Ff),k)$ and $X_{\leq n}$ be $\bigvee_{1\leq k\leq n}(\bigvee_{b_k(X)} S^k)$. For convenience, we also take $K_{\leq0}=X_{\leq0}=*$. Next, we assemble the maps constructed above to compatible maps of augmented $\Ee_{\infty}$-$\Ff$-algebras
	\[v_{\leq n}\colon K_{\leq n}\otimes\Ff\longrightarrow X_{\leq n}\otimes\Ff\]
	by induction on $n$. To this end, we need a weaker form of Theorem \ref{thm2}. 

\begin{prop}\label{prop:weak}
	For $Y,Z\in\mathcal{S}_*$, there is an equivalence of augmented $\Ee_{\infty}$-$\Ff$-algebras
	\[(Y\times\Sigma^2Z)\otimes\Ff\simeq(Y\vee\Sigma^2Z\vee(Y\wedge\Sigma^2Z))\otimes\Ff.\]
\end{prop}
\begin{proof}
	By Lemma \ref{lem:reduce tensor} and Lemma \ref{lem:S2oFp}, there is an equivalence of augmented $\Ee_{\infty}$-$\Ff$-algebras
	\begin{equation}\label{eq:sigma2z}
		\Sigma^2Z\otimes\Ff\simeq Z\odot(S^2\otimes\Ff)\simeq Z\odot(\Ff\oplus\Sigma^3\Ff)\simeq\Ff\otimes\left(Z\odot_{\Ss}(\Ss\oplus\Sigma^3\Ss)\right),
	\end{equation}
	since $-\otimes\Ff\colon\mathrm{Sp}\to\mathrm{Mod}_{\Ff}$ is symmetric monoidal and preserves colimits. Hence we obtain that
	\begin{equation*}
		\begin{split}
			(Y\times\Sigma^2Z)\otimes\Ff & \simeq Y\otimes(\Sigma^2Z\otimes\Ff)\simeq (Y\otimes\Ff)\otimes\left(Y\otimes\left(Z\odot_{\Ss}(\Ss\oplus\Sigma^3\Ss)\right)\right)\\
			& \simeq(Y\otimes\Ff)\otimes_{\Ff}(Y\otimes_{\Ff}(\Sigma^2Z\otimes\Ff))\\
			& \simeq(Y\otimes\Ff)\otimes_{\Ff}(Y_+\odot(\Sigma^2Z\otimes\Ff))\\
			& \simeq(Y\otimes\Ff)\otimes_{\Ff}((Y_+\wedge\Sigma^2Z)\otimes\Ff),
		\end{split}
	\end{equation*}
	where the base point of $Y_+$ is the added point. Here the second and third equivalences follow from the equivalence \eqref{eq:sigma2z}, and the rest follow from Lemma \ref{lem:reduce tensor}. Moreover, a direct computation implies that the map
	\[\Sigma Y_+\longrightarrow\Sigma Y_+\vee\Sigma Y_+\xrightarrow{\Sigma q\vee\Sigma r}S^1\vee \Sigma Y\]
	is an equivalence in $\mathcal{S}_*$, where $q$ is the coproduct of the collapsing map $Y\to*$ and the identity map of a point, while $r$ is the identity map on $Y$ and sends the added point to the base point of $Y$. In particular, $Y_+\wedge\Sigma^2Z\simeq \Sigma^2Z\vee(Y\wedge\Sigma^2Z)$. Hence we obtain that
	\[(Y\times\Sigma^2Z)\otimes\Ff\simeq(Y\otimes\Ff)\otimes_{\Ff}((\Sigma^2Z\vee(Y\wedge\Sigma^2Z))\otimes\Ff))\simeq(Y\vee\Sigma^2Z\vee(Y\wedge\Sigma^2Z))\otimes\Ff.\qedhere\]
\end{proof}

\begin{const}\label{const:v}
	We construct compatible maps of augmented $\Ee_{\infty}$-$\Ff$-algebras $v_{\leq n}$
	by induction on $n$. For $n=0$, take $v_{\leq0}$ to be the identity map. Suppose that $v_{\leq n}$ has been constructed. Choose a well-ordered basis $B_{n+1}=\{b_i |i<\kappa\}$ of $H_{n+1}(X;\Ff)$ for some ordinal $\kappa$. For each $i\leq\kappa$, set $H_i:=\bigoplus_{j<i}\Ff\{b_j\}$. We construct $v_{\leq n+1}$ by transfinite induction on $i$. More precisely, we construct compatible maps
	\[f_i\colon(K_{\leq n}\times K(H_i,n+1))\otimes\Ff\longrightarrow (X_{\leq n}\vee\bigvee_{j<i}S^{n+1})\otimes\Ff,\]
	for $i\leq\kappa$, and take $v_{\leq n+1}$ to be $f_{\kappa}$.
	
	For $i=0$, take $f_0$ to be $v_{\leq n}$. If $i$ is a successor ordinal, write $i=j+1$ and suppose that $f_j$ has been constructed. Since $K(H_{i},n+1)\simeq K(H_j,n+1)\times K(\Ff,n+1)$, Lemma \ref{lem:vn} gives a map of augmented $\Ee_{\infty}$-$\Ff$-algebras
	\begin{equation*}
		\begin{split}
			g_i\colon & \left(K_{\leq n}\times K(H_{i},n+1)\right)\otimes\Ff\simeq K(\Ff,n+1)\otimes((K_{\leq n}\times K(H_j,n+1))\otimes\Ff)\\
			& \xrightarrow{id\otimes f_j}K(\Ff,n+1)\otimes((X_{\leq n}\vee\bigvee_{k<j}S^{n+1})\otimes\Ff)\simeq(X_{\leq n}\vee\bigvee_{k<j}S^{n+1})\otimes (K(\Ff,n+1)\otimes\Ff)\\
			& \xrightarrow{id\otimes v_{n+1}}(X_{\leq n}\vee\bigvee_{k<j}S^{n+1})\otimes (S^{n+1}\otimes\Ff)\simeq((X_{\leq n}\vee\bigvee_{k<j}S^{n+1})\times S^{n+1})\otimes\Ff.
		\end{split}
	\end{equation*}
	When $n\geq1$, Proposition \ref{prop:weak} gives a map of augmented $\Ee_{\infty}$-$\Ff$-algebras
	\[f_i^{\prime}\colon((X_{\leq n}\vee\bigvee_{k<j}S^{n+1})\times S^{n+1})\otimes\Ff\to (X_{\leq n}\vee\bigvee_{k<i}S^{n+1})\otimes\Ff.\]
	When $n=0$, $X_{\leq0}=*$. Hence Theorem \ref{thm:T2} also gives a map of augmented $\Ee_{\infty}$-$\Ff$-algebras $f^{\prime}_i\colon((\bigvee_{k<j}S^{n+1})\times S^{n+1})\otimes\Ff\to (\bigvee_{k<i}S^{n+1})\otimes\Ff$. In either case, we take $f_i$ to be $f_i^{\prime}\circ g_i$.
	
	If $i$ is a nonzero limit ordinal, suppose that the compatible maps $f_j$ have been constructed for all $j<i$. Since homotopy groups commute with filtered colimits, there is an equivalence $K(H_i,n+1)\simeq\mathrm{colim}_{j<i}K(H_j,n+1)$. Moreover, since $K_{\leq n}\times-$, $X_{\leq n}\vee-$ and $-\otimes\Ff$ preserve filtered colimits, we take $f_i$ to be $\mathrm{colim}_{j<i}f_j$. This completes the induction.\qed
\end{const}

Since $\prod_{n\geq1}K(H_n(X;\Ff),n)\simeq\mathrm{colim}_nK_{\leq n}$, $\bigvee_{n\geq1}\bigvee_{b_n(X)} S^n\simeq\mathrm{colim}_nX_{\leq n}$ and $-\otimes\Ff$ preserves colimits, $\mathrm{colim}_nv_{\leq n}$ gives a map of augmented $\Ee_{\infty}$-$\Ff$-algebras
	\[\mathrm{colim}_nv_{\leq n}\colon\left(\prod_{n\geq1}K(H_n(X;\Ff),n)\right)\otimes\Ff\longrightarrow A.\]
	The desired map $v$ is taken to be $\mathrm{colim}_nv_{\leq n}$.

\subsection{Proof of Theorem \ref{thm2} and its applications}\label{subsec4.2}
Now, we can prove Theorem \ref{thm2} and give two applications of it.

\begin{proof}[Proof of Theorem \ref{thm2}]
	Since both $X$ and $\bigvee_{n\geq1}\bigvee_{b_n(X)} S^n$ are connected, both augmentations induce isomorphisms on the zeroth homotopy groups. Hence Lemma \ref{lem:Lconnect} implies that it suffices to show that $\gamma_X$ induces an equivalence $f\colon\Ff\otimes_{X\otimes\Ff}L_{X\otimes\Ff/\Ff}\to\Ff\otimes_AL_{A/\Ff}$.
	
	By \cite[\S7.3]{HA}, the functor $\Ff\otimes_{-}L_{-/\Ff}\colon\mathrm{CAlg}_{\Ff}^{\mathrm{aug}}\to\mathrm{Mod}_{\Ff}$ is left adjoint to the trivial square-zero extension functor. Hence it preserves colimits. In particular, we obtain that
	\begin{equation}\label{eq:reduce L}
		\begin{split}
			\Ff\otimes_{X\otimes\Ff}L_{X\otimes\Ff/\Ff}& \simeq\Ff\otimes_{X\odot(\Ff\otimes\Ff)}L_{X\odot(\Ff\otimes\Ff)/\Ff}\\
			& \simeq X\odot_{\mathrm{Sp}}(\Ff\otimes_{\Ff\otimes\Ff}L_{\Ff\otimes\Ff/\Ff})\simeq X\odot_{\mathrm{Sp}}L_{\Ff/\Ss}.
		\end{split}
	\end{equation}
	Hence the choice of bases $\{B_n\}$ in Construction \ref{const:v} gives a span of isomorphisms
	\[\pi_n(\Ff\otimes_{X\otimes\Ff}L_{X\otimes\Ff/\Ff})\xleftarrow[\ \cong \ ]{\ \varphi\ }\bigoplus_{1\leq k\leq n}H_k(X;\Ff)\otimes_{\Ff}\pi_{n-k}(L_{\Ff/\Ss})\xrightarrow[\ \cong \ ]{\ \psi \ }\pi_n(\Ff\otimes_AL_{A/\Ff}),\]
	for any $n\geq1$. We claim that $\psi^{-1}\circ f_n\circ\varphi$ is an isomorphism, which implies that $f_n:=\pi_n(f)$ is an isomorphism. Indeed, for each $1\leq k\leq n$, the Hurewicz theorem gives an isomorphism
	\[H_k\left(\prod_{m\geq1}K(H_m(X;\Ff),m);\Ff\right)\cong H_k(K_{\leq k-1};\Ff)\oplus H_k(X;\Ff).\]
	Note that, under the equivalence \eqref{eq:reduce L}, $f_n$ can be identified as $v_*\circ((\prod_{m\geq1}u_m)_*\otimes id)$, where $v_*$ is the map of homotopy groups of cotangent complexes induced by $v$. By the construction of $u_m$, the composition
	\[H_k(X;\Ff)\xrightarrow{\ (\prod_{m\geq1}u_m)_* \ }H_k\left(\prod_{m\geq1}K(H_m(X;\Ff),m);\Ff\right)\cong H_k(K_{\leq k-1};\Ff)\oplus H_k(X;\Ff)\xrightarrow{\ \mathrm{pr}_2 \ }H_k(X;\Ff)\]
	is the identity. That is, for $b\in B_k$, $(\prod_{m\geq1}u_m)_*(b)=(b^{\prime},b)\in H_k(K_{\leq k-1};\Ff)\oplus H_k(X;\Ff)$ for some $b^{\prime}\in H_k(K_{\leq k-1};\Ff)$. By Construction \ref{const:v}, the map $K_{\leq k-1}\otimes\Ff\to(\prod_{m\geq1}K(H_m(X;\Ff),m))\otimes\Ff\xrightarrow{v}A$ factors through $X_{\leq k-1}\otimes\Ff$. Hence we obtain that
	\[\psi^{-1}\circ v_*((b^{\prime},0)\otimes x)\in\bigoplus_{1\leq i< k}H_i(X;\Ff)\otimes_{\Ff}\pi_{n-i}(L_{\Ff/\Ss})\]
	for $x\in\pi_{n-k}(L_{\Ff/\Ss})$. Moreover, the composition
	\[S^k\otimes\Ff\xrightarrow{\ \iota\otimes\Ff \ }K(\Ff,k)\otimes\Ff\longrightarrow(\prod_{m\geq1}K(H_m(X;\Ff),m))\otimes\Ff\xrightarrow{\ v\ }A\]
	is equivalent to applying $-\otimes\Ff$ to the inclusion of the summand indexed by $b$ by the construction of $v$. Here the second map is induced by the inclusion $\Ff\to H_k(X;\Ff)$ sending $1$ to $b$. Hence we obtain that
	\[\psi^{-1}\circ v_*((0,b)\otimes x)=b\otimes x\]
	by Lemma \ref{lem:vn}. Therefore, we have that
	\begin{equation*}
		\begin{split}
			\psi^{-1}\circ f_n\circ\varphi(b\otimes x) & =\psi^{-1}\circ v_*\circ ((\prod_{m\geq1}u_m)_*\otimes id)(b\otimes x)=\psi^{-1}\circ v_*((b^{\prime},b)\otimes x)\\
			& =b\otimes x+\psi^{-1}(v_*((b^{\prime},0)\otimes x)).
		\end{split}
	\end{equation*}
	In other words, we have that
	\[\psi^{-1}\circ f_n\circ\varphi(b\otimes x)-b\otimes x\in\bigoplus_{1\leq i< k}H_i(X;\Ff)\otimes_{\Ff}\pi_{n-i}(L_{\Ff/\Ss}).\]
	Hence $\psi^{-1}\circ f_n\circ\varphi-id$ is nilpotent, which implies that $\psi^{-1}\circ f_n\circ\varphi$ is an isomorphism. Since $X$ is connected, $f_0$ is also an isomorphism. Therefore, $f$ is an equivalence.
\end{proof}

\begin{cor}\label{cor:LR/Fp}
	Let $X$ be a connected pointed space and $R$ be a connective $\Ee_{\infty}$-$\Ff$-algebra with $L_{R/\Ff}\simeq0$. There is a noncanonical equivalence of augmented $\Ee_{\infty}$-$R$-algebras
	\[X\otimes R\simeq(\bigvee_{n\geq1}\bigvee_{b_n(X)} S^n)\otimes R.\]
\end{cor}
\begin{proof}
	By \cite[Theorem 1.3]{Lun21}, the canonical map $(S^1\otimes\Ff)\otimes_{\Ff}R\to S^1\otimes R$ is an equivalence of augmented $\Ee_{\infty}$-$R$-algebras. Hence $(Y\otimes\Ff)\otimes_{\Ff}R\to Y\otimes R$ is also an equivalence of augmented $\Ee_{\infty}$-$R$-algebras for any connected pointed space $Y$ by \cite[Theorem 5.7]{RSV22}. In particular, we obtain that
	\[X\otimes R\simeq(X\otimes\Ff)\otimes_{\Ff}R\simeq\left((\bigvee_{n\geq1}\bigvee_{b_n(X)} S^n)\otimes\Ff\right)\otimes_{\Ff}R\simeq(\bigvee_{n\geq1}\bigvee_{b_n(X)} S^n)\otimes R.\qedhere\]
\end{proof}

We end this section by proving Theorem \ref{thm3}. This answers the question of Lindenstrauss--Richter in \cite{LR22} by taking $R$ to be $\Ff$. Before proving this, we recall the definition of infinite tensor products. Let $R$ be an $\Ee_{\infty}$-ring and $\{M_i\}_{i\in I}$ be a family of $R$-modules equipped with maps $R\to M_i$. The infinite tensor product of $\{M_i\}_{i\in I}$ over $R$ is defined to be
\[\bigotimes_{i\in I}^RM_i:=\operatorname*{colim}_{\substack{J\subseteq I\\ J\text{ finite}}}\bigotimes_{j\in J}^RM_j,\]
where $\bigotimes_{j\in J}^RM_j$ denotes the tensor product of $M_j$ over $R$. Moreover, the transition maps are induced by maps $R\to M_i$. When $R=\Ss$, we omit the superscript $R$.

\begin{proof}[Proof of Theorem \ref{thm3}]
	By \cite[Theorem 1.3]{BM22}, there is an equivalence of $\Ee_2$-$\Ff$-algebras $S^1\otimes\Ff\simeq\Ff[\Omega S^3].$
	A similar argument as in the proof of Lemma \ref{lem:vn} implies that this equivalence is augmented. Moreover, Lemma \ref{lem:reduce tensor} and Lemma \ref{lem:S2oFp} give equivalences of augmented $\Ee_{\infty}$-$\Ff$-algebras
	\begin{equation*}
		\begin{split}
			S^n\otimes\Ff & \simeq S^{n-2}\odot(S^2\otimes\Ff)\simeq S^{n-2}\odot(\Ff\oplus\Sigma^3\Ff)\\
			& \simeq S^{n-2}\odot(\Ff\otimes(\Ss\oplus\Sigma^3\Ss))\simeq\Ff\otimes(S^{n-2}\odot_{\Ss}(\Ss\oplus\Sigma^3\Ss))
		\end{split}
	\end{equation*}
	for $n\geq2$. In particular, $S^n\otimes\Ff$ is equivalent to $\Ff\otimes(S^{n-2}\odot_{\Ss}(\Ss\oplus\Sigma^3\Ss))$ as augmented $\Ee_2$-rings. Set
	\[A_n=\begin{cases}
		\Ss[\Omega S^3], & n=1\\
		S^{n-2}\odot_{\Ss}(\Ss\oplus\Sigma^3\Ss), & n\geq2.
	\end{cases}\]
	Hence, by the proof of Corollary \ref{cor:LR/Fp} and above equivalences, we obtain an equivalence of augmented $\Ee_2$-$R$-algebras 
	\begin{equation}\label{eq:An}
		S^n\otimes R\simeq R\otimes A_n.
	\end{equation}
	
	Now, for a pointed space $X$, write $X=\coprod_{x\in\pi_0(X)}X_x$ for its decomposition into connected components and choose a base point for each component with the original base point unchanged. By Corollary \ref{cor:LR/Fp} and the equivalence \eqref{eq:An}, there is an equivalence of $\Ee_2$-$R$-algebras
	\begin{equation*}
		\begin{split}
			X\otimes R & \simeq\bigotimes_{x\in\pi_0(X)}(X_x\otimes R)\simeq\bigotimes_{x\in\pi_0(X)}\left(\bigotimes_{n\geq1}^R\bigotimes_{b_n(X_x)}^RS^n\otimes R\right)\simeq\bigotimes_{x\in\pi_0(X)}\left(\bigotimes_{n\geq1}^R\bigotimes_{b_n(X_x)}^RR\otimes A_n\right)\\
			& \simeq\bigotimes_{x\in\pi_0(X)}\left(R\otimes(\bigotimes_{n\geq1}\bigotimes_{b_n(X_x)}A_n)\right)\simeq\left(\bigotimes_{x\in\pi_0(X)}R\right)\otimes\left(\bigotimes_{n\geq1}\bigotimes_{b_n(X)}A_n)\right),
		\end{split}
	\end{equation*}
	since the $R$-algebra structure on $X\otimes R$ is induced by the inclusion of the base point of $X$. In particular, $X\otimes R$ depends only on the dimension of $H_n(X;\Ff)$ for $n\geq0$. Consequently, if $Y$ is another pointed space with $\Sigma X\simeq\Sigma Y$, then $X\otimes R$ is equivalent to $Y\otimes R$ as $\Ee_2$-algebras.
\end{proof}

\section{A counterexample to $\Ee_{\infty}$-stability of $\Ff$}\label{sec6}
Now, we have shown that $\Ff$ is $\Ee_2$-stable and that it is $\Ee_{\infty}$-stable with respect to connected spaces. However, as we mentioned in the introduction, $\Ee_3$-stability of $\Ff$ fails for arbitrary spaces. Consequently, we conclude this paper by proving Theorem \ref{thm1}. For convenience, let
\[Q=\begin{cases}
	Q^4, & p=2,\\
	Q^2, & p>2,
\end{cases}\]
where $Q^s$ is the Dyer--Lashof operation. We need the following lemma.

\begin{lem}\label{lem:DL}
	Let $u\in H_2(S^1\otimes\Ff;\Ff)$ be the Hurewicz image of $\mu$. Then there is an isomorphism of $\mathcal{A}_*$-Hopf algebras $H_*(S^1\otimes\Ff;\Ff)\cong\mathcal{A}_*[u]$, where $\mathcal{A}_*$ is the dual Steenrod algebra. Moreover, $Q(u)=au+bu^p$ for some $a\in\mathcal{A}_{4p-4}$ and $0\neq b\in\mathcal{A}_{2p-2}$.
\end{lem}
\begin{proof}
	The isomorphism follows from \cite[Theorem 5.12]{AR05} by taking $m=0$. Moreover, Proposition 4.9 and Proposition 5.9 in \cite{AR05} imply that $u$ and $Q(u)$ are primitive. In particular, $Q(u)=au+bu^p$ for some $a\in\mathcal{A}_{4p-4}$ and $b\in\mathcal{A}_{2p-2}$, since $|Q(u)|=4p-2$. Since $u$ is the Hurewicz image of $\mu$, all positive-degree dual Steenrod operations vanish on $u$. Hence we obtain that
	\[\begin{cases}
		\mathrm{Sq}_*^2(Q(u))=Q^2(u)=u^2, & p=2,\\
		P_*^1(Q(u))=-(p-1)Q^1(u)=u^p, & p>2.
	\end{cases}\]
	by the Nishida relations. On the other hand, the Cartan formula implies that
	\[\begin{cases}
		\mathrm{Sq}_*^2(au+bu^2)=\mathrm{Sq}_*^2(a)u+\mathrm{Sq}_*^2(b)u^2, & p=2,\\
		P_*^1(au+bu^p)=P_*^1(a)u+P_*^1(b)u^p, & p>2.
	\end{cases}\]
	Therefore, $b$ is nonzero.
\end{proof}

Finally, we prove Theorem \ref{thm1}. For convenience, let $X$ be $\{*\}\coprod(S^1\vee S^1)$ and $Y$ be $S^1\coprod S^1$.

\begin{proof}[Proof of Theorem \ref{thm1}]
	Since $-\otimes\Ff$ preserves colimits, there are equivalences
	\[X\otimes\Ff\simeq\Ff\otimes(S^1\otimes\Ff)\otimes_{\Ff}(S^1\otimes\Ff)\simeq(\Ff\otimes\Ff)\otimes_{\Ff}(S^1\otimes\Ff)\otimes_{\Ff}(S^1\otimes\Ff),\]
	and
	\[ Y\otimes\Ff\simeq(S^1\otimes\Ff)\otimes(S^1\otimes\Ff)\simeq\left((S^1\otimes\Ff)\otimes\Ff\right)\otimes_{\Ff}(S^1\otimes\Ff).\]
	Hence Lemma \ref{lem:DL} implies that there are isomorphisms of $\Ff$-algebras
	\[H_*(X\otimes\Ff;\Ff)\cong(\mathcal{A}_*\otimes_{\Ff}\mathcal{A}_*)[u_1,u_2],\qquad H_*(Y\otimes\Ff;\Ff)\cong(\mathcal{A}_*\otimes_{\Ff}\mathcal{A}_*)[v_1,v_2],\]
	where $u_i$ and $v_i$ are the images of $u$ under the $i$-th circle inclusions for $i=1,2$. For $c\in\mathcal{A}_*$, write $c_1$ for $c\otimes1\in\mathcal{A}_*\otimes_{\Ff}\mathcal{A}_*$ and $c_2$ for $1\otimes c\in\mathcal{A}_*\otimes_{\Ff}\mathcal{A}_*$. It follows from Lemma \ref{lem:DL} that 
	\begin{equation}\label{eq:Q(u) and Q(v)}
		Q(u_i)=a_2u_i+b_2u_i^p, \qquad Q(v_i)=a_iv_i+b_iv_i^p
	\end{equation}
	for $i=1,2$. Note that both coefficients in the first equality lie in the second factor of $\mathcal{A}_*\otimes_{\Ff}\mathcal{A}_*$, since the first copy of $\mathcal{A}_*$ corresponds to the isolated point of $X$. 
	
	Suppose that there is an equivalence of $\Ee_3$-rings $f\colon X\otimes\Ff\xrightarrow{\simeq}Y\otimes\Ff$. By \cite[p.1245]{AR05}, $Q$ is well-defined for elements of degree two and is preserved by $f_*\colon(\mathcal{A}_*\otimes_{\Ff}\mathcal{A}_*)[u_1,u_2]\xrightarrow{\cong}(\mathcal{A}_*\otimes_{\Ff}\mathcal{A}_*)[v_1,v_2]$. Moreover, since both $\Ee_3$-ring structures extend to $\Ee_{\infty}$-ring structures, $Q$ is additive. Since $\mathcal{A}_*$ has no indecomposable elements of degree $2$, every element of $(\mathcal{A}_*\otimes_{\Ff}\mathcal{A}_*)_2$ is decomposable. Hence $f_*$ induces an isomorphism on indecomposables in degree two. In particular, there is another basis $\{w_1,w_2\}$ of $\Ff\{f_*(u_1),f_*(u_2)\}$ such that $w_i=v_i+x_i$ with $x_i\in(\mathcal{A}_*\otimes_{\Ff}\mathcal{A}_*)_2$ for $i=1,2$. Moreover, Equation \eqref{eq:Q(u) and Q(v)} implies that $Q(w_i)=f_*(a_2)w_i+f_*(b_2)w_i^p$, since $w_i\in\Ff\{f_*(u_1),f_*(u_2)\}$. Hence, we obtain that
	\begin{equation}\label{eq:wQ(w)}
		w_1Q(w_2)-w_2Q(w_1)=f_*(b_2)(w_1w_2^p-w_1^pw_2).
	\end{equation}
	On the other hand, we can compute $Q(w_i)$ in $(\mathcal{A}_*\otimes_{\Ff}\mathcal{A}_*)[v_1,v_2]$ directly. That is, we have that
	\begin{equation}\label{eq:Q(wi)}
		\begin{split}
			Q(w_i) & =Q(v_i)+Q(x_i)=a_iv_i+b_iv_i^p+Q(x_i)\\
			& =a_i(w_i-x_i)+b_i(w_i-x_i)^p+Q(x_i)\\
			& =a_iw_i+b_iw_i^p+(Q(x_i)-a_ix_i-b_ix_i^p).
		\end{split}
	\end{equation}
	Substituting Equation \eqref{eq:Q(wi)} into Equation \eqref{eq:wQ(w)}, we obtain that
	\begin{equation*}
		\begin{split}
			& f_*(b_2)(w_1w_2^p-w_1^pw_2)\\
			& =(a_2-a_1)w_1w_2+b_2w_1w_2^p-b_1w_1^pw_2+(Q(x_2)-a_2x_2-b_2x_2^p)w_1-(Q(x_1)-a_1x_1-b_1x_1^p)w_2.
		\end{split}
	\end{equation*}
	Since $x_i$ belongs to $\mathcal{A}_*\otimes_{\Ff}\mathcal{A}_*$, $Q(x_i)$ still belongs to $\mathcal{A}_*\otimes_{\Ff}\mathcal{A}_*$. Hence comparing the coefficients of $w_1w_2^p$ and $w_1^pw_2$ implies that $b_2=b_1$. However, since $b$ is nonzero by Lemma \ref{lem:DL}, $b_1\neq b_2$, a contradiction.
\end{proof}

\end{document}